\documentclass[a4paper,12pt,english,reqno]{amsart}
\usepackage[utf8]{inputenc}
\usepackage[main=english]{babel}
\usepackage{amsmath,amssymb}
\usepackage{fullpage}
\usepackage{url}
\usepackage{enumitem}
\usepackage{hyperref}
\hypersetup{
  colorlinks=true,
  linkcolor=blue,
  citecolor=blue,
  urlcolor=blue
}
\newtheorem{thm}{Theorem}
\newtheorem{cor}[thm]{Corollary}
\newtheorem{lem}[thm]{Lemma}

\newtheorem{conj}[thm]{Conjecture}
\newtheorem{exam}[thm]{Example}

\newcommand{\Q}{{\mathbb Q}}

\DeclareMathOperator{\disc}{disc}
\DeclareMathOperator{\Res}{Res}
\newcommand{\DD}{\mathrm{DD}}
\newcommand{\F}{\mathbb F}
\newcommand{\abar}{\overline a}
\newcommand{\red}[1]{\overline{#1}}
\newcommand{\ceil}[1]{\left\lceil #1\right\rceil}
\newcommand{\floor}[1]{\left\lfloor #1\right\rfloor}

\title[On a conjecture of Anderson, Asarhasa, Bertelli, Gundlach and O'Dorney]{On a conjecture of Anderson, Asarhasa, Bertelli, Gundlach and O'Dorney}
\author{Nguyen Duy Tan}
\address{Faculty of Mathematics and Informatics, Hanoi University of Science and Technology, 1 Dai Co Viet Road, Hanoi, Vietnam}
\email{tan.nguyenduy@hust.edu.vn}
\author{Nguyen Xuan Tho}
\address{Faculty of Mathematics and Informatics, Hanoi University of Science and Technology}
\email{tho.nguyenxuan1@hust.edu.vn}
     \date{\today}
     \keywords{double discriminant, critical values, Gauss valuation}
     \subjclass[2020]{11C08, 11S05, 13P15}
\begin{document}
\begin{abstract}
We settle Conjecture 4.1 of Anderson, Asarhasa, Bertelli, Gundlach and O'Dorney
from [The structure of the double discriminant, Bull. Lond. Math. Soc. 59 (2027), e70600].
More precisely, let $f(x)=a_nx^n+\cdots+a_1x+a_0$ be the general polynomial of degree $n\geq 2$.
For each $0\leq k\leq n$, we prove that the greatest common divisor of the coefficients of
$\disc_{a_k}(\disc_x f)$ is
\[
2^{4(\lceil k/2\rceil+\lceil(n-k)/2\rceil-1)}
\gcd\big(k^k,(n-k)^{n-k}\big)^2.
\]
\end{abstract}
\maketitle\raggedbottom

\section{Introduction}\label{Sec1}
Let $n\geq 2$ be an integer and let $a_0,\ldots,a_n$ be independent indeterminates.
In a recent paper \cite{A}, Anderson, Asarhasa, Bertelli, Gundlach and O'Dorney studied the double discriminant
\[
\DD_{n,k}=\disc_{a_k}D_n,\qquad D_n=\disc_x f(x),
\]
where $f(x)=a_nx^n+\cdots+a_1x+a_0$ and $0\leq k\leq n$.
As in \cite[\S4]{A}, let $c_{n,k}$ be the positive greatest common divisor of the
coefficients of $\DD_{n,k}$ as a polynomial in the $a_i$ with $i\ne k$.

Anderson et al.~\cite[Theorem~1.1]{A} gave a factorization of $\DD_{n,k}$
and computed $c_{n,k}$ for $n\leq 6$. For $7\leq n\leq 15$, they gave
multiples of $c_{n,k}$ which they expected to be the exact values
\cite[Table~1 and \S4]{A}.
Let $\nu_p$ denote the $p$-adic valuation normalized by $\nu_p(p)=1$.
Since $c_{n,k}=c_{n,n-k}$ by \cite[Lemma~2.6]{A}, we state their conjecture
in the following form.

\begin{conj}\cite[Conjecture~4.1]{A}\label{Conj}
Let $0\leq k\leq n/2$.
\begin{enumerate}[label=\textup{(\alph*)}]
\item If $k>0$, then $c_{n,k}$ and $2\gcd(k,n)$ have the same prime divisors.
Moreover, $c_{n,0}=2^{4\lfloor(n-1)/2\rfloor}$.
\item We have $\nu_2(c_{n,k})\geq 4\lfloor(n-1)/2\rfloor$, with equality for $k=0$.
\item For every prime $p$, $2p$ divides $\nu_p(c_{n,k})$.
\end{enumerate}
\end{conj}

Anderson et al.~\cite[Proposition~4.3]{A} proved that
$\nu_2(c_{n,k})\geq 2\lfloor(n-1)/2\rfloor$ for all $k$ and that
$\nu_2(c_{n,k})\geq 2\lfloor n/2\rfloor$ for $1\leq k\leq n/2$.
Lewenstein Sanpera \cite[Theorem~4.12, p.~49]{LS} stated the odd prime
part of (a) in his bachelor's thesis. More precisely, for an odd prime $p$,
\[
p\mid c_{n,k}\ \Longleftrightarrow\ p\mid\gcd(n,k)\quad (1\leq k<n),
\qquad p\nmid c_{n,0}c_{n,n}.
\]
His argument uses the leading and subleading coefficients of $D_n$ in $a_k$ modulo $p$.
For $p=2$, he studied the resultant of $D_n$ and its derivative with
respect to $a_k$. See \cite[\S4.2 and Remark~4.13]{LS}.

In this paper, we prove Conjecture \ref{Conj} by determining $c_{n,k}$ explicitly.
\begin{thm}\label{main}
Let $n\geq 2$ and $0\leq k\leq n$. Put $q=\lceil k/2\rceil+\lceil(n-k)/2\rceil-1$. Then
\begin{equation}\label{content}
c_{n,k}=2^{4q}\gcd\big(k^k,(n-k)^{n-k}\big)^2\qquad (0^0=1).
\end{equation}
\end{thm}
\begin{cor}\label{Cor}
Conjecture \ref{Conj} is true. Moreover, if $n$ is odd, then
$\nu_2(c_{n,k})=4\lfloor(n-1)/2\rfloor$ for all $0\leq k\leq n$.
If $n$ is even, then equality holds if and only if $k=0$ or $k=n$.
\end{cor}

\begin{exam}
For $n=12$ and $k=4,6$, we have $q=5$ in both cases. By \eqref{content},
\[
\begin{aligned}
c_{12,4}&=2^{20}\gcd(4^4,8^8)^2=2^{20}(2^8)^2=2^{36},\\
c_{12,6}&=2^{20}\gcd(6^6,6^6)^2=2^{20}(2^6 3^6)^2=2^{32}3^{12}.
\end{aligned}
\]
These are the corresponding entries in \cite[Table~1]{A}.
\end{exam}

Our proof starts with the formulas of Anderson et al.~\cite[Lemma~3.3 and
Corollary~3.7]{A} for $\DD_{n,k}$ in terms of critical values.
We compute the $p$-adic valuation of each difference of two critical values.
The critical points of nonzero valuation account for the gcd in \eqref{content}
once we include the leading coefficient of $D_n$. For $p=2$, there are
$q$ pairs of unit critical points with the same reduction. Each pair
contributes a factor $2^4$.

\section{Preliminaries}\label{Sec2}
For a prime $p$, put $w_p(0)=0$ and $w_p(d)=d\nu_p(d)$ for $d\geq1$.
Then $\nu_p(d^d)=w_p(d)$ for all $d\geq0$. Thus it suffices to prove
\begin{equation}\label{valuation}
\nu_p(c_{n,k})=2\min\{w_p(k),w_p(n-k)\}+
\begin{cases}
0&\text{if }p\ne 2,\\
4q&\text{if }p=2
\end{cases}
\end{equation}
for every prime $p$.
For $n=2$, as observed in \cite[Remark~1.2]{A}, we have $D_2=a_1^2-4a_0a_2$, whence
$\DD_{2,0}=\DD_{2,2}=1$ and $\DD_{2,1}=16a_0a_2$.
This proves \eqref{content} in this case.
Henceforth $n\geq3$. Reversing the coefficients interchanges $k$ and $n-k$
by \cite[Lemma~2.6]{A}. We may therefore assume $0\leq k\leq n/2$.
In particular $n-k\geq2$.

\subsection{A formula for the double discriminant}\label{critical}
Following \cite[\S\S3.1--3.2]{A}, write $f(x)=f_0(x)+a_kx^k$ and put
\[
 F(x)=\frac{f(x)}{x^k},\qquad
 F_0(x)=\frac{f_0(x)}{x^k}=\sum_{\substack{0\leq i\leq n\\i\ne k}}a_ix^{i-k}.
\]
For $k>0$, let
\[
 g(x)=xf'(x)-kf(x)=\sum_{i=0}^n(i-k)a_ix^i
 =x^{k+1}F'(x)=x^{k+1}F_0'(x).
\]
For $k=0$, we write $g=f_0'$ and $F_0=f_0$.
As in \cite[proof of Proposition~4.3]{A}, let $n'$ and $\ell$ denote the
degree and the leading coefficient of $D_n$ in $a_k$, respectively.
By \cite[Proposition~2.4]{A},
\[
 n'=\deg g=\begin{cases}n-1&\text{if }k=0,\\ n&\text{if }k>0.\end{cases}
\]
Let $s_1,\ldots,s_{n'}$ be the roots of $g$. They are nonzero since
$g(0)=a_1$ for $k=0$ and $g(0)=-ka_0$ for $k>0$.

For $k>0$, Anderson et al.~\cite[Corollary~3.9]{A} proved that these roots
are distinct. We give an argument which also works for $k=0$ and which
we shall use again in odd characteristic. Write $F_0'=a_{k+1}+H$.
Since the constant term of $H'$ is $2a_{k+2}$, we have $H'\ne0$.
A multiple root $s$ of $g$ would satisfy $H'(s)=0$ and $a_{k+1}=-H(s)$.
The first equality makes $s$ algebraic over $\Q(a_i:i\notin\{k,k+1\})$,
contrary to the second.

We recall the computation in \cite[Lemmas~3.3 and 3.6]{A}.
Put $N=n(n-1)/2$. Suppose first that $k>0$. Since $g(\alpha)=\alpha f'(\alpha)$ for every root
$\alpha$ of $f$, we have
\[
 \Res(f,g)=a_n^n\prod_{f(\alpha)=0}\alpha f'(\alpha)
 =a_n^n\frac{(-1)^na_0}{a_n}\frac{\Res(f,f')}{a_n^{n-1}}
 =(-1)^na_0\Res(f,f').
\]
Hence $\Res(g,f)=(-1)^{n^2}\Res(f,g)=a_0\Res(f,f')$.
It follows that
\[
 D_n=\frac{(-1)^N}{a_0a_n}\Res(g,f)
 =(-1)^N\frac{((n-k)a_n)^n}{a_0a_n}\prod_{i=1}^n f(s_i).
\]
Comparing the leading and constant terms of $g$, we get
\[
 \prod_{i=1}^n s_i=(-1)^{n+1}\frac{ka_0}{(n-k)a_n}.
\]
For $k=0$, we have $g=f'$ and hence
\[
 D_n=(-1)^N a_n^{-1}\Res(f',f)
 =(-1)^N n^na_n^{n-1}\prod_{i=1}^{n-1}f(s_i).
\]
Substituting
$f(s_i)=s_i^k(a_k+F_0(s_i))$ and using $k(n+1)\equiv k(n-k)\pmod 2$, we get
\[
 D_n=\ell\prod_{i=1}^{n'}(a_k+F_0(s_i)),\qquad
 \ell=\begin{cases}
 (-1)^{N-k(n-k)}\dfrac{(ka_0)^k((n-k)a_n)^{n-k}}{a_0a_n}&\text{if }k>0,\\[6pt]
 (-1)^N n^n a_n^{n-1}&\text{if }k=0.
 \end{cases}
\]
Since $g$ is independent of $a_k$, the roots of $D_n$ in $a_k$ are $-F_0(s_i)$.
Taking the discriminant in $a_k$ gives \cite[(10) and Corollary~3.7]{A}
\begin{equation}\label{product}
 \DD_{n,k}=\ell^{2n'-2}\prod_{i<j}(F_0(s_i)-F_0(s_j))^2.
\end{equation}

\subsection{The Gauss valuation}
Fix a prime $p$. On $\Q_p(a_0,\ldots,\widehat{a_k},\ldots,a_n)$
take the Gauss valuation $v$ extending $\nu_p$. Thus for a polynomial
in the $a_i$ with $i\ne k$ we have
\[
 v\left(\sum\limits_{j=0}^{r} c_j a^j\right)=\min_{0\leq j\leq r 0}\nu_p(c_j),\qquad c_j\in\Q_p.
\]
We put $v(0)=+\infty$. Let $K$ be the completion of this field and let $L=K(s_1,\ldots,s_{n'})$
be the splitting field of $g$ over $K$. We also write $v$ for its unique
extension to $L$. Since $[L:K]$ is finite, $L$ is complete.
An element $u$ of $L$ is integral if $v(u)\geq0$ and is
a unit if $v(u)=0$. For integral $u$, let $\red u$ denote its image in
the residue field of $L$. We reduce polynomials coefficientwise.

The residue field of $K$ is $\kappa=\F_p(\abar_i:i\ne k)$.
Indeed, completion preserves the residue field, and any quotient of valuation
zero can be written with numerator and denominator of Gauss valuation zero.
The $\abar_i$ with $i\ne k$ are algebraically independent over $\F_p$ since a lift of a
nonzero polynomial over $\F_p$ has Gauss valuation zero.

By the definition of $c_{n,k}$, we have $v(\DD_{n,k})=\nu_p(c_{n,k})$. Put $e_0=w_p(k)$ and $e_n=w_p(n-k)$.
Since each $a_i$ with $i\ne k$ is a unit, $v(\ell)=e_0+e_n$. By \eqref{product},
\begin{equation}\label{sum}
 \frac12\nu_p(c_{n,k})=(n'-1)(e_0+e_n)+\sum_{i<j}v(F_0(s_i)-F_0(s_j)).
\end{equation}

\goodbreak The leading coefficient of $g$ need not be a unit. We shall use the following lemma.
\begin{lem}\label{reduction}
Let
\[
 P(x)=c\prod_{i=1}^d(x-u_i),\qquad c,u_1,\ldots,u_d\in L,\quad c\ne0.
\]
Suppose that all coefficients of $P$ are integral and at least one is a unit.
If $r$ roots have positive valuation, counted with multiplicity, then
\[
 \red P(x)=\lambda x^r\prod_{v(u_i)=0}(x-\red{u_i}),\qquad \lambda\ne0.
\]
For a simple unit root $s=u_j$ of $P$ we have
\begin{equation}\label{deriv}
 v(P'(s))=\sum_{\substack{i\ne j,\ v(u_i)=0\\\red{u_i}=\red s}}v(s-u_i).
\end{equation}
\end{lem}
\begin{proof}
Write
\[
 P(x)=C\prod_{v(u_i)<0}(1-x/u_i)\prod_{v(u_i)\geq0}(x-u_i),
 \qquad C=c\prod_{v(u_i)<0}(-u_i).
\]
The first product reduces to $1$ and the second to a monic polynomial.
Thus their product has Gauss valuation zero, whence $v(C)=0$.
This gives the first assertion with $\lambda=\red C$.
To compute $P'(s)$, remove the factor $x-s$ and put $x=s$.
The remaining factors are units except for $s-u_i$ with $i\ne j$
and $\red{u_i}=\red s$. This proves \eqref{deriv}.
\end{proof}

\section{The contribution of the critical points of nonzero valuation}\label{Sec3}
Let $U$ be the set of unit roots of $g$. We first prove that
\begin{equation}\label{unit}
 \frac12\nu_p(c_{n,k})=\min\{e_0,e_n\}+
 \sum_{\{s,t\}\subset U}v(F_0(s)-F_0(t)),
\end{equation}
where the sum is over unordered pairs of distinct elements.

\begin{lem}\label{poles}
The polynomial $g$ has a root of positive valuation if and only if $e_0>0$.
In this case there is exactly one such root $s_-$, and
\[
 v(s_-)=\nu_p(k),\qquad v(F_0(s_-))=-e_0.
\]
The polynomial $g$ has a root of negative valuation if and only if $e_n>0$.
In this case there is exactly one such root $s_+$, and
\[
 v(s_+)=-\nu_p(n-k),\qquad v(F_0(s_+))=-e_n.
\]
If both roots occur, then $v(F_0(s_-)-F_0(s_+))=-\max\{e_0,e_n\}$.
\end{lem}
\begin{proof}
The coefficients of $g$ are integral and one of them is $a_{k+1}$, a unit.
If $e_0=0$, then $g(0)$ is a unit, so $g$ has no root of positive valuation.
If $e_0>0$, then $p\mid k$ and $k\geq2$. Write
\[
 g(x)=-ka_0+(1-k)a_1x+x^2R(x)
\]
with $R$ integral and $(1-k)a_1$ a unit.
The reduction has a simple zero at $0$. By Lemma~\ref{reduction},
there is precisely one root $s_-$ of positive valuation. Since
\[
 s_-\big((1-k)a_1+s_-R(s_-)\big)=ka_0,
\]
we have $v(s_-)=\nu_p(k)$. In $F_0(s_-)$ the term $a_0s_-^{-k}$
has strictly smaller valuation than every other term. This gives
$v(F_0(s_-))=-e_0$.

For both $k=0$ and $k>0$, we have
\[
 x^{n'}g(1/x)=(n-k)a_n+(n-k-1)a_{n-1}x+x^2S(x)
\]
with $S$ integral. If $p\nmid(n-k)$, the constant term is a unit.
If $p\mid(n-k)$, the reduction has a simple zero at $0$. Thus in the latter case
there is exactly one root $s_+$ of $g$ of negative valuation. Putting $y=1/s_+$ gives
\[
 y\big((n-k-1)a_{n-1}+yS(y)\big)=-(n-k)a_n.
\]
Hence $v(y)=\nu_p(n-k)$ and $v(F_0(s_+))=v(a_ns_+^{n-k})=-e_n$.

Suppose now that both roots occur. If $e_0\ne e_n$, the two critical values have
different valuations and the assertion follows. Let $e_0=e_n>0$.
Write $k=p^ru$ and $n-k=p^dw$ with $p\nmid uw$.
Since $1-k\equiv 1-n+k\equiv 1\pmod p$, the equations for $s_-$ and $y$ give
\[
 \red{p^{-r}s_-}=\frac{\red u\,\abar_0}{\abar_1},
 \qquad
 \red{p^{-d}s_+^{-1}}=\frac{\red w\,\abar_n}{\abar_{n-1}}.
\]
Keeping the unique term of least valuation in each critical value, we obtain
\begin{align*}
 \red{p^{e_0} F_0(s_-)}
 &=\left(\frac{1}{\red u}\right)^k
       \abar_0^{\,1-k}\abar_1^{\,k},\\
 \red{p^{e_n} F_0(s_+)}
 &=\left(\frac{1}{\red w}\right)^{n-k}
       \abar_n^{\,1-n+k}\abar_{n-1}^{\,n-k}.
\end{align*}
Since $k\geq2$ and $n-k\geq2$, we have $n\geq4$.
The first expression involves only $\abar_0,\abar_1$ and the second only
$\abar_{n-1},\abar_n$. By algebraic independence they are distinct.
Thus $v(F_0(s_-)-F_0(s_+))=-e_0$.
\end{proof}

For $s\in U$ we have $v(F_0(s))\geq0$. Thus $v(F_0(s)-F_0(s_-))=-e_0$ if $s_-$ exists,
and $v(F_0(s)-F_0(s_+))=-e_n$ if $s_+$ exists. If both exist, there are $n'-2$
unit roots. By Lemma~\ref{poles}, the terms in \eqref{sum} outside the sum in
\eqref{unit} add up to
\[
 (n'-1)(e_0+e_n)-(n'-2)e_0-(n'-2)e_n-\max\{e_0,e_n\}=\min\{e_0,e_n\}.
\]
If only $s_-$ occurs, the sum is $(n'-1)e_0-(n'-1)e_0=0$, and similarly
for $s_+$. If neither occurs, $e_0=e_n=0$. This proves \eqref{unit}.

\section{Proofs of Theorem \ref{main} and Corollary \ref{Cor}}\label{Sec4}
\subsection{ Case \texorpdfstring{$p>2$}{p>2}}
The nonzero roots of $\red g$ are the nonzero zeros
of $\red{F_0}'$ with the same multiplicities. The argument of \S\ref{critical}
applies over $\F_p$ since $2\abar_{k+2}\ne0$ and the $\abar_i$ with $i\ne k$
are algebraically independent. Thus these roots are simple. By Lemma~\ref{reduction},
distinct elements of $U$ have distinct reductions.

Let $\alpha,\beta$ be nonzero roots of $\red g$.
Since they are simple, $\kappa(\alpha,\beta)/\kappa$ is separable.
The derivation $\partial=\partial/\partial\abar_{k+1}$ therefore extends to
$\kappa(\alpha,\beta)$. Indeed, when adjoining a root $z$ of a separable
minimal polynomial $P$, put $\partial z=-(\partial P)(z)/P'(z)$, where
$\partial P$ is obtained by differentiating the coefficients. This respects
the relation $P(z)=0$ and all its multiples.

Suppose $\red{F_0}(\alpha)=\red{F_0}(\beta)$. Since the coefficient of
$\abar_{k+1}$ in $\red{F_0}(x)$ is $x$, differentiation gives
\[
 \alpha+\red{F_0}'(\alpha)\partial\alpha
 =\beta+\red{F_0}'(\beta)\partial\beta.
\]
Hence $\alpha=\beta$. Thus the sum in \eqref{unit} is zero, proving \eqref{valuation} for odd $p$.

\subsection{Case \texorpdfstring{$p=2$}{p = 2}}
Only the odd powers of $x$ in $F_0$ contribute to
$\red{F_0}'$. Let $j_0$ be the smallest odd integer in $[-k,n-k]$.
There are $\ceil{k/2}$ negative and $\ceil{(n-k)/2}$ positive odd integers
in this interval. Consequently,
\begin{equation}\label{square}
 \red{F_0}'(x)=x^{j_0-1}Q(x^2),\qquad
 Q(Y)=\sum_{i=0}^q\abar_{k+j_0+2i}Y^i.
\end{equation}
We have $\deg Q=q$ and $Q(0)\ne0$. To see that $Q$ is separable, write $Q(Y)=\abar_{k+j_0}+R(Y)$.
The constant term of $R'$ is $\abar_{k+j_0+2}\ne0$. A common root of
$Q$ and $R'$ would express $\abar_{k+j_0}$ as an element algebraic over
the field generated by the other coefficients.

Let $\gamma_1,\ldots,\gamma_q$ be the roots of $Q$ in an algebraic closure of $\kappa$.
Write $\gamma_i=\alpha_i^2$. Since $x^2-\gamma_i=(x-\alpha_i)^2$, the nonzero
roots of $\red g$ are precisely the $\alpha_i$, each of multiplicity two.
By Lemma~\ref{reduction}, exactly two roots of $g$ reduce to each $\alpha_i$.
They are distinct since $g$ is separable. Relabeling the unit roots, we get
\[
 U=\bigcup_{i=1}^q\{s_i,t_i\},\qquad \red{s_i}=\red{t_i}=\alpha_i.
\]

For $r\geq0$ put
\[
 F_0^{[r]}(x)=\sum_{\substack{0\leq i\leq n\\i\ne k}}\binom{i-k}{r}a_ix^{i-k-r}.
\]
In particular,
$F_0''=2F_0^{[2]}$. For every positive integer $a$, we have
$\binom{-a}{r}=(-1)^r\binom{a+r-1}{r}$, so all these Hasse
derivatives take integral values at units.

\begin{lem}\label{b2}
If $s,t\in U$ have distinct reductions, then $v(F_0(s)-F_0(t))=0$.
Moreover, $v(F_0^{[2]}(s))=0$ for every $s\in U$.
\end{lem}
\begin{proof}
Put $\kappa_0=\F_2(\abar_i:i\notin\{k,k+2\})$. As $\abar_{k+2}$ does not occur in
\eqref{square}, all the $\alpha_i$ are algebraic over $\kappa_0$.
For $i\ne j$ we have
\[
 \red{F_0}(\alpha_i)-\red{F_0}(\alpha_j)
 =\abar_{k+2}(\alpha_i^2-\alpha_j^2)+C,
 \qquad C\in\kappa_0(\alpha_i,\alpha_j).
\]
Since $\alpha_i\ne\alpha_j$, we have $\alpha_i^2\ne\alpha_j^2$.
Moreover, $\abar_{k+2}$ is transcendental over $\kappa_0(\alpha_i,\alpha_j)$. This proves the first assertion.
For $\red s=\alpha_i$ the term containing $a_{k+2}$ in $F_0^{[2]}$ gives
\[
 \red{F_0^{[2]}(s)}=\abar_{k+2}+C_i,\qquad C_i\in\kappa_0(\alpha_i),
\]
which is again nonzero.
\end{proof}

\begin{lem}\label{distance}
Let $s,t$ be distinct elements of $U$ with the same reduction. Then
\[
 v(s-t)=1,\qquad v(F_0(s)-F_0(t))=2.
\]
\end{lem}
\begin{proof}
By Lemma~\ref{b2},
\[
 v(F_0''(s))=v(2F_0^{[2]}(s))=1.
\]
For $k>0$, differentiating $g=x^{k+1}F_0'$ and using $F_0'(s)=0$ gives
$g'(s)=s^{k+1}F_0''(s)$. For $k=0$ we have $g'=F_0''$.
Thus $v(g'(s))=1$ in either case. Since $t$ is the only other unit
root with reduction $\red s$, equation~\eqref{deriv} gives $v(s-t)=1$.

\goodbreak Put $h=t-s$. For any integer $a>0$ we have
\[
 (s+h)^{-a}=s^{-a}\sum_{r\geq0}(-1)^r
 \binom{a+r-1}{r}(h/s)^r.
\]
The series converges whenever $v(h)>0$ since $s$ is a unit and $L$ is complete.
Thus, using $F_0'(s)=0$, we get
\[
 F_0(t)-F_0(s)=h^2F_0^{[2]}(s)+\sum_{r\geq3}h^r F_0^{[r]}(s).
\]
Since $v(h)=1$ and $F_0^{[2]}(s)$ is a unit, the first term has valuation $2$.
Each term in the sum has valuation at least $3$.
This proves the second assertion.
\end{proof}

\begin{proof}[Proof of Theorem \ref{main}]
It remains to prove \eqref{valuation} for $p=2$. By Lemmas~\ref{b2} and~\ref{distance}, the only nonzero terms in the sum
in \eqref{unit} are the $q$ terms corresponding to $\{s_i,t_i\}$, and
each is equal to $2$. Therefore
\[
 \nu_2(c_{n,k})=2\min\{w_2(k),w_2(n-k)\}+4q.
\]
Together with the calculation for odd primes this proves
\eqref{valuation}, and hence \eqref{content}.
\end{proof}

\begin{proof}[Proof of Corollary \ref{Cor}]
Suppose that $0<k<n$. Then $q\geq 1$. Hence $2\mid c_{n,k}$.
For any odd prime $p$, by \eqref{content},
\[
p\mid c_{n,k}\Longleftrightarrow p\mid k\ \text{and}\ p\mid(n-k)
\Longleftrightarrow p\mid\gcd(k,n).
\]
For $k=0$, we have $q=\lceil n/2\rceil-1=\lfloor(n-1)/2\rfloor$ and
$\gcd(0^0,n^n)=1$. Thus $c_{n,0}=c_{n,n}=2^{4\lfloor(n-1)/2\rfloor}$.
This proves part (a).

If $n$ is odd, one of $k$ and $n-k$ is even and the other is odd. Hence
$q=(n-1)/2$ and $\min\{w_2(k),w_2(n-k)\}=0$. By \eqref{valuation},
$\nu_2(c_{n,k})=2(n-1)$. Suppose that $n$ is even and $0<k<n$.
If $k$ and $n-k$ are odd, then $q=n/2$. If $k$ and $n-k$ are even, then $q=n/2-1$
and $\min\{w_2(k),w_2(n-k)\}\geq 2$. In both cases
\[
\nu_2(c_{n,k})\geq 2n>4\floor{\frac{n-1}{2}}.
\]
This proves part (b) and the assertion concerning equality.

Finally, for any prime $p$ and any integer $d\geq 0$, we have $p\mid w_p(d)$.
Indeed, $w_p(d)=0$ if $d=0$ or $p\nmid d$, and $p\mid d\nu_p(d)$ otherwise. Hence $2p\mid 2\min\{w_p(k),w_p(n-k)\}$.
For $p=2$ we also have $2p\mid4q$. Now part (c) follows from \eqref{valuation}.
\end{proof}

\section{AI Declaration}
Codex (OpenAI) was used to derive the formula for $c_{n,k}$, develop and check the proof. The authors verify the proofs again. We take full responsibility for the content of this paper.

\end{document}